\documentclass[11pt]{amsart}

\usepackage{amssymb}
\usepackage{enumitem,booktabs}
\usepackage{needspace}
\usepackage[hidelinks]{hyperref}
\hypersetup{
 pdftitle={Maximal triply even binary codes from Hermitian unitals},
 pdfauthor={Koichi Betsumiya, Yusuke Kasai, Akihiro Munemasa, Yuto Nogata},
 pdfkeywords={maximal triply even binary code, Hermitian unital, strongly regular graph, invariant submodule}
}

\allowdisplaybreaks

\newtheorem{theorem}{Theorem}[section]
\newtheorem{proposition}[theorem]{Proposition}
\newtheorem{lemma}[theorem]{Lemma}
\newtheorem{corollary}[theorem]{Corollary}
\newtheorem{fact}[theorem]{Fact}
\theoremstyle{definition}
\newtheorem{definition}[theorem]{Definition}
\newtheorem{remark}[theorem]{Remark}

\newcommand{\F}{\mathbb F}
\newcommand{\Z}{\mathbb Z}
\newcommand{\one}{\mathbf 1}
\newcommand{\wt}{\operatorname{wt}}
\newcommand{\supp}{\operatorname{supp}}
\newcommand{\PGU}{\operatorname{PGU}}
\newcommand{\srg}{\operatorname{srg}}

\AddToHook{cmd/@adminfootnotes/before}{\setlength{\normalparindent}{0pt}}

\title[Maximal Triply Even Binary Codes]
{Maximal triply even binary codes from Hermitian unitals}
\author[Betsumiya, Kasai, Munemasa, Nogata]{
Koichi Betsumiya$^{*1\,*3}$, Yusuke Kasai$^{*1\,*4}$,\\
Akihiro Munemasa$^{*2\,*5}$, Yuto Nogata$^{*1\,*6}$}
\thanks{$^{*1}$ Graduate School of Science and Technology,
Hirosaki University.}
\thanks{$^{*2}$ Graduate School of Information Sciences,
Tohoku University, Sendai, Miyagi, Japan\\
\phantom{$^{*2}$} School of Science, China University of Geosciences,
Beijing, China.}
\thanks{$^{*3}$ Email: betsumi@hirosaki-u.ac.jp.}
\thanks{$^{*4}$ Email: h25ms106@hirosaki-u.ac.jp.}
\thanks{$^{*5}$ Email: munemasa@tohoku.ac.jp.}
\thanks{$^{*6}$ Corresponding author. Email: h26ds201@hirosaki-u.ac.jp.}

\date{}

\begin{document}

\begin{abstract}
For a finite set $\Omega$, a binary linear code $C\subseteq\mathbb{F}_2^\Omega$ is called a triply even binary code if $\operatorname{wt}(c)\equiv 0\pmod{8}$ for every $c\in C$, where $\operatorname{wt}(c)$ denotes the Hamming weight of $c$.
A triply even binary code is maximal if it is not properly contained in any triply even binary code of the same length.
It is known that maximal triply even binary codes can be
constructed from doubly even self-dual binary codes
by generalized doubling.
Let $q$ be an odd prime power and $\mathcal H_q$ be the
Hermitian unital of order $q$, which is a $2$-$(q^3+1,q+1,1)$ design.
Let $U_q$ be the binary linear code generated by the incidence
vectors of the blocks of $\mathcal H_q$.
We show that $U_q^\perp$ and its shortening at any coordinate
are each triply even if and only if $q\equiv7\pmod8$.
In this case, they are maximal triply even binary codes with
parameters $[q^3+1,q^2-q+1]$ and $[q^3,q^2-q]$, respectively.
We also prove that, for $q\equiv 7\pmod{8}$,
neither code is equivalent to any code obtained by
extended or generalized doubling of a doubly even binary code.
\end{abstract}

\maketitle

\section{Introduction}

We begin by recalling the definition of a maximal triply even binary code.

Let $\Omega$ be a finite set. A subspace
$C\subseteq\mathbb F_2^\Omega$ is called a
\emph{binary linear code}.
If $|\Omega|=N$ and $\dim C=K$, then $C$ is called an
\emph{$[N,K]$ binary linear code}.
For $c=(c_\omega)_{\omega\in\Omega}\in\mathbb F_2^\Omega$,
define its \emph{support} and \emph{Hamming weight} by
$\supp(c):=\{\omega\in\Omega\mid c_\omega\neq 0\}$ and
$\wt(c):=|\supp(c)|$, respectively.

\begin{definition}
A binary linear code $C\subseteq\mathbb F_2^\Omega$ is called a
\emph{triply even binary code} if
$\wt(c)\equiv0\pmod8$ for every $c\in C$.
A triply even binary code $C$ is called a
\emph{maximal triply even binary code} if there is no triply even
binary code $C'$ satisfying
$
 C\subsetneq C'\subsetneq\mathbb F_2^\Omega$.
\end{definition}

The classification of maximal triply even binary codes is
important since every triply even binary code is a subcode of one.

A binary linear code $C\subseteq\mathbb F_2^\Omega$ is \emph{doubly even}
if $4\mid\wt(c)$ for every $c\in C$, and \emph{self-dual} if
$C=C^\perp$, where $C^\perp:=\{u\in\mathbb F_2^\Omega\mid
\sum_{\omega\in\Omega}u_\omega c_\omega=0\text{ for all }c\in C\}$.
For a doubly even binary code $C$ of length $m$, put
\[
 R(C):=\left\{r\in C\;\middle|\;
 \begin{aligned}
  &\wt(r)\equiv0\pmod8,\\
  &|\supp(r)\cap\supp(c)|\equiv0\pmod4\ (c\in C)
 \end{aligned}
 \right\}.
\]
Let $0_n$ and $1_n$ denote the all-$0$ and all-$1$ vectors
of length $n$, respectively.
For $x\in\F_2^s$ and $y\in\F_2^t$, let
$(x\mid y)\in\F_2^{s+t}$ denote their concatenation.
Following \cite[Definition~7]{BetsumiyaMunemasa}, define the
\emph{extended doubling} and the \emph{generalized doubling}
of the doubly even binary code $C$ by
\begin{align}
 \mathcal D(C)&:=\langle(1_m\mathrel{\mid} 0_m),(0_m\mathrel{\mid} 1_m),(c\mathrel{\mid} c)\mid c\in C\rangle_{\F_2},
   \notag\\*
 \widetilde{\mathcal D}(C)&:=\{(c\mathrel{\mid} c+r)\mid c\in C,\ r\in R(C)\},
   \label{eq:generalized-doubling}
\end{align}
respectively. The extended doubling is triply even if and only if
$8\mid m$, and the generalized doubling is always triply even.
By \cite[Proposition~10]{BetsumiyaMunemasa}, the generalized doubling
of a doubly even self-dual binary code is maximal triply even.

By \cite[Example~12, Theorem~29 and Table~2]{BetsumiyaMunemasa}, there are
exactly $10$ equivalence classes of maximal triply even binary codes
of length $48$. Of these, $9$ are represented by the generalized
doublings of the $9$ inequivalent doubly even self-dual binary codes
of length $24$. For the remaining class, we use the following fact about codes
constructed from triangular graphs.

\begin{fact}[{\cite[\S4, Lemma~17]{BetsumiyaMunemasa}}]
\label{fac:betsumiya_2TEC}
Let $m\ge4$ be an integer and $C(T_m)$ be the binary linear
code generated by the rows of the adjacency matrix of the
triangular graph $T_m$. Then $C(T_m)$ is a maximal triply even
binary code if and only if $m\equiv2\pmod4$.
\end{fact}

A representative of the remaining class is
the maximal triply even binary code
$
 \widehat C(T_{10}):=
 \langle 1_{48},(c\mathrel{\mid} 0_3)\mid c\in C(T_{10})\rangle_{\F_2}
$
\cite[\S4, Theorem~18]{BetsumiyaMunemasa}.
Its subcodes were used in \cite{Lam2011} to construct $10$ new
holomorphic framed vertex operator algebras of central charge $24$.

Motivated by these results, we use Hermitian unitals to construct
maximal triply even binary codes that arise from neither extended nor
generalized doubling.

\Needspace{10\baselineskip}
\begin{remark}\label{rem:reduction-doubling}
Let $C\subseteq\F_2^m$ be a doubly even binary code and suppose
that a maximal triply even binary code $T$ is permutation equivalent
to $\mathcal D(C)$. Then $8\mid m$, so $B:=C+\langle 1_m\rangle$
is also doubly even. Since $(1_m\mid 1_m)\in\mathcal D(C)$ and
$1_m\in R(B)$, we have
$\mathcal D(C)=\mathcal D(B)\subseteq\widetilde{\mathcal D}(B)$.

As $\widetilde{\mathcal D}(B)$ is triply even, the maximality of
$\mathcal D(C)$ gives $\mathcal D(C)=\widetilde{\mathcal D}(B)$.
Thus, to determine whether a maximal triply even binary code is
equivalent to an extended or generalized doubling of a doubly even
binary code, it suffices to consider generalized doublings.
\end{remark}

Let $q$ be an odd prime power and $\mathcal H_q$ be the
Hermitian unital of order $q$, which is a $2$-$(q^3+1,q+1,1)$ design.
Let $U_q$ be the binary linear code generated by the incidence
vectors of the blocks of $\mathcal H_q$.

We denote the \emph{shortened code} of $C\subseteq\F_2^\Omega$ at $P\in\Omega$ by
\[
 S_P(C):=\left\{(c_Q)_{Q\in\Omega\setminus\{P\}}
 \;\middle|\; c\in C,\ c_P=0\right\}.
\]
\Needspace{10\baselineskip}
Our main result is the following.

\begin{theorem}\label{thm:main}
Let $q$ be an odd prime power. Fix any point $P$ of $\mathcal H_q$.
$U_q^\perp$ and $S_P(U_q^\perp)$ are each triply even
if and only if $q\equiv7\pmod8$. In this case, they are maximal triply
even binary codes with parameters $[q^3+1,q^2-q+1]$ and $[q^3,q^2-q]$,
respectively, and neither code is equivalent to an extended
or generalized doubling of a doubly even binary code.
\end{theorem}

We prove Theorem~\ref{thm:main} at the end of \S~\ref{sec:non-doubling}.
In the proof, we use the identification
of these codes with codes arising from strongly regular graphs
associated with Hermitian unitals.

\section{Graphs and codes from the Hermitian unital}\label{sec:preliminaries}
In this section, we define the graphs and codes considered in this paper.

Let $q$ be a prime power and put $V=\F_{q^2}^3$.
The \emph{projective plane} associated with $V$ is
$\mathrm{PG}(V):=\{\langle u\rangle\mid u\in V\setminus\{0_3\}\}$,
whose elements are called \emph{projective points}.
For a two-dimensional subspace $L$ of $V$, the set
$\ell_L:=\mathrm{PG}(L)
=\{\langle u\rangle\mid u\in L\setminus\{0_3\}\}$
is called a \emph{projective line}.
Fix the nondegenerate Hermitian form $h:V\times V\to\F_{q^2}$ given by
\begin{equation}\label{eq:hermitian-form}
 h((X,Y,Z),(X',Y',Z'))=X^qZ'+Z^qX'-Y^qY'.
\end{equation}
A projective point $\langle u\rangle$ is called \emph{isotropic}
if $h(u,u)=0$.

\begin{definition}\label{def:hermitian-point-set}
Let $\mathcal U:=\{\langle u\rangle\in\mathrm{PG}(V)\mid h(u,u)=0\}$
be the set of isotropic points with respect to $h$.
By \eqref{eq:hermitian-form},
\begin{equation}\label{eq:unital-coordinates}
 \mathcal U
 =\left\{\langle(X,Y,Z)\rangle\in\mathrm{PG}(V)
       \;\middle|\; X^qZ+XZ^q=Y^{q+1}\right\}.
\end{equation}
\end{definition}

Put $p_\infty:=\langle(1,0,0)\rangle\in\mathcal U$.
By \eqref{eq:unital-coordinates}, this is the only point of
$\mathcal U$ with $Z=0$.
Every other point of $\mathcal U$ has a unique representative
of the form $(x,y,1)$. Thus
\begin{equation}\label{eq:unital-affine-decomposition}
 \mathcal U
 =\{\langle(1,0,0)\rangle\}
 \sqcup
 \left\{\langle(x,y,1)\rangle
 \;\middle|\;
 x,y\in\F_{q^2},\ x+x^q=y^{q+1}\right\}.
\end{equation}

\begin{fact}[{\cite[\S3.1.6, \S6.2.4]{BVM}}]\label{fac:unital-lines}
Every projective line $\ell$ of $\mathrm{PG}(V)$ satisfies
exactly one of the following conditions.
\begin{enumerate}[label=\textup{(L\arabic*)},ref=L\arabic*]
 \item\label{cond:L1} $|\ell\cap\mathcal U|=1$.
 In this case, $\ell$ is called a \emph{tangent} to $\mathcal U$.
 \item\label{cond:L2} $|\ell\cap\mathcal U|=q+1$.
 In this case, $\ell$ is called a \emph{secant} to $\mathcal U$.
\end{enumerate}
\end{fact}

\begin{definition}[{\cite[\S6.2.4]{BVM}}]
\label{def:hermitian-unital}
Let $\mathcal B:=\{\ell\cap\mathcal U\mid
\ell\text{ is a secant to }\mathcal U\}$.
The pair $\mathcal H_q:=(\mathcal U,\mathcal B)$ is called
the \emph{Hermitian unital}.
\end{definition}
The Hermitian unital $\mathcal H_q$ is a
$2$-$(q^3+1,q+1,1)$ design \cite[\S2]{Hiss}.

\begin{definition}\label{def:unital-block-code}
Let $q$ be an odd prime power. For $S\subseteq\mathcal U$, define its
\emph{incidence vector} $\one_S\in\F_2^{\mathcal U}$ by
\[
 (\one_S)_P:=
 \begin{cases}
  1,&P\in S,\\
  0,&P\notin S
 \end{cases}
 \qquad(P\in\mathcal U).
\]
The \emph{binary incidence code} of the Hermitian unital $\mathcal H_q$ is defined by
\[U_q:=\langle\one_b\mid b\in\mathcal B\rangle_{\F_2}
 \subseteq\F_2^{\mathcal U}. \]
\end{definition}

\begin{remark}\label{rem:incidence-not-triply-even}
For every odd prime power $q$, $U_q$ is not a triply even binary code.
Indeed, let $b,b'$ be distinct blocks through a point $P$.
Since $\mathcal H_q$ is a $2$-$(q^3+1,q+1,1)$ design,
$b\cap b'=\{P\}$. Thus $\one_b+\one_{b'}\in U_q$ has weight
$2(q+1)-2=2q$, and $8\nmid 2q$.
\end{remark}

We next define two-graphs and their descendant graphs.
For a simple graph $\Gamma$ on a vertex set $\Omega$,
write $P\sim Q$ when $P,Q\in\Omega$ are adjacent, and let
$N(P):=\{Q\in\Omega\mid P\sim Q\}$ denote the
\emph{neighborhood} of $P$.

\begin{definition}[{\cite[\S1.1.12]{BVM}}]
Let $\Omega$ be a finite set and $\mathcal T\subseteq\binom{\Omega}{3}$.
The pair $(\Omega,\mathcal T)$ is called a \emph{two-graph} if
$|\mathcal T\cap\binom{S}{3}|\equiv0\pmod2$
for every $S\in\binom{\Omega}{4}$.
Its \emph{complement} is the two-graph
$(\Omega,\binom{\Omega}{3}\setminus\mathcal T)$.
For $p\in\Omega$, the \emph{descendant graph} at $p$
is the graph on $\Omega\setminus\{p\}$ in which distinct vertices
$P,Q$ are adjacent if $\{p,P,Q\}\in\mathcal T$.
\end{definition}

An element $x\in\F_{q^2}^{\times}$ is called a \emph{square}
if $x=y^2$ for some $y\in\F_{q^2}^{\times}$, and a
\emph{nonsquare} otherwise.
Let $P=\langle u\rangle,Q=\langle v\rangle,R=\langle w\rangle$
be distinct points of $\mathcal U$.
The product $h(u,v)h(v,w)h(w,u)$ is nonzero
(see \cite[\S\S2.7.3--2.7.4]{BVM}).
For odd $q$, whether it is a square depends only on $\{P,Q,R\}$
\cite[\S8.10.1]{BVM}; for even $q$, it is always a square.
Define $\sigma(P,Q,R)\in\F_2$ by
\[
\sigma(P,Q,R):=
 \begin{cases}
  1,&\text{if }h(u,v)h(v,w)h(w,u)\text{ is a nonsquare},\\
  0,&\text{if }h(u,v)h(v,w)h(w,u)\text{ is a square},
 \end{cases}
\]
and put
\[
\begin{aligned}
 \mathcal T^-&:=\{\{P,Q,R\}\in\tbinom{\mathcal U}{3}
                   \mid \sigma(P,Q,R)=1\},\\
 \mathcal T^+&:=\{\{P,Q,R\}\in\tbinom{\mathcal U}{3}
                   \mid \sigma(P,Q,R)=0\}.
\end{aligned}
\]

\begin{fact}[{\cite[\S8.10.1]{BVM}}]
\label{fac:unital-two-graphs}
If $q$ is odd, then $(\mathcal U,\mathcal T^\varepsilon)$
is a two-graph for each $\varepsilon\in\{+,-\}$.
\end{fact}
\begin{remark}\label{remark:Talor} In \cite[\S8.10.1]{BVM},
the term {\it unitary two-graph} refers to $(\mathcal U,\mathcal T^-)$ when $q \equiv 1 \pmod 4$, and to $(\mathcal U,\mathcal T^+)$ when $q \equiv 3 \pmod 4$. In each case, the other two-graph is its complement.
\end{remark}

\begin{remark}\label{remark:T-T+qeven}
If $q$ is even, then every nonzero element of $\F_{q^2}$ is a square,
so $\mathcal T^-=\varnothing$ and
$\mathcal T^+=\binom{\mathcal U}{3}$.
Thus both $(\mathcal U,\mathcal T^-)$ and
$(\mathcal U,\mathcal T^+)$ are two-graphs.
\end{remark}

\begin{definition}
For $\varepsilon\in\{+,-\}$, let $\Gamma_q^\varepsilon$ be the
descendant graph of $(\mathcal U,\mathcal T^\varepsilon)$ at $p_\infty$.
Its vertex set is $\mathcal U':=\mathcal U\setminus\{p_\infty\}$,
and distinct vertices $P,Q\in\mathcal U'$ satisfy
\begin{equation}\label{eq:descendant-adjacency}
 P\sim Q\Longleftrightarrow
 \{p_\infty,P,Q\}\in\mathcal T^\varepsilon.
\end{equation}
The graphs $\Gamma_q^-$ and $\Gamma_q^+$ are complements of each other.
\end{definition}

\begin{definition}\label{def:strongly-regular-graph}
Let $\Gamma$ be a finite simple graph on a vertex set $\Omega$,
and let $v,k,\lambda,\mu$ be integers with
$0\le k\le v-1$ and $\lambda,\mu\ge0$.
The graph $\Gamma$ is called a \emph{strongly regular graph}
with parameters $(v,k,\lambda,\mu)$,
written $\srg(v,k,\lambda,\mu)$,
if $|\Omega|=v$, $\Gamma$ is $k$-regular,
and every pair of distinct vertices $P,Q\in\Omega$ satisfies
\begin{equation}\label{eq:srgcondition}
|N(P)\cap N(Q)|=
 \begin{cases}
  \lambda,&P\sim Q,\\
  \mu,&P\not\sim Q.
 \end{cases}
\end{equation}
\end{definition}

If $q$ is odd, then $\Gamma_q^\varepsilon$ is a strongly regular graph
on $v=q^3$ vertices with degree $k$ satisfying $0<k<v-1$
\cite[\S8.10.1]{BVM}.
The parameters of $\Gamma_q^-$ and $\Gamma_q^+$ are given in
Tables~\ref{tab:unital-srg-minus} and~\ref{tab:unital-srg-plus}, respectively.
If $q$ is even, then $\Gamma_q^-$ and $\Gamma_q^+$ are, respectively,
the edgeless and complete graphs on $q^3$ vertices
by Remark~\ref{remark:T-T+qeven}.

\begin{definition}\label{def:graph-codes}
For $P\in\mathcal U'$, let $r_P^\varepsilon\in\F_2^{\mathcal U'}$
denote the row of the adjacency matrix of $\Gamma_q^\varepsilon$ indexed by $P$.
Let $\iota:\F_2^{\mathcal U'}\to\F_2^{\mathcal U}$ be the map
that appends a zero coordinate at $p_\infty$.
Define
\begin{equation}\label{eq:defiofDqDq'}
 D_q^{\prime\varepsilon}:=\langle r_P^\varepsilon\mid P\in\mathcal U'\rangle_{\F_2},
 \qquad
 D_q^\varepsilon:=\langle1_{q^3+1},\iota(D_q^{\prime\varepsilon})\rangle_{\F_2}.
\end{equation}
\end{definition}
Since $D_q^\varepsilon=\langle1_{q^3+1}\rangle_{\F_2}\oplus\iota(D_q^{\prime\varepsilon})$,
we have
\begin{equation}\label{eq:shortenDqDq'}
S_{p_\infty}(D_q^\varepsilon)=D_q^{\prime\varepsilon}.
\end{equation}

\begin{proposition}\label{prop:graph-codes-qeven}
Let $q$ be an even prime power.
Then $D_q^{\prime-}=\{0_{q^3}\}$, and none of
$D_q^{\prime+}$, $D_q^-$, and $D_q^+$
is a triply even binary code.
\end{proposition}
\begin{proof}
By Remark~\ref{remark:T-T+qeven},
$\Gamma_q^-$ and $\Gamma_q^+$ are the edgeless and complete graphs
on $q^3$ vertices, respectively.
Hence $D_q^{\prime-}=\{0_{q^3}\}$, whereas an adjacency row
$r_P^+\in D_q^{\prime+}$ has odd weight $q^3-1$.
Also, $1_{q^3+1}\in D_q^-, D_q^+$ has odd weight $q^3+1$.
Thus none of these three codes is triply even.
\end{proof}

In view of Proposition~\ref{prop:graph-codes-qeven},
we assume for the remainder of the paper that $q$ is an odd prime power.

\begin{fact}[{\cite[Propositions~5.1(c), 5.2, 6.2 and~6.3]{BWH}}]
\label{fac:unital-graph-codes}\leavevmode
\begin{enumerate}[label=\textup{(U\arabic*)},ref=(U\arabic*)]
 \item\label{it:unital-mod-one} If $q\equiv1\pmod4$, then $U_q=(D_q^-)^\perp=D_q^+$.
 \item\label{it:unital-mod-three} If $q\equiv3\pmod4$, then $D_q^-\subseteq U_q\subseteq(D_q^-)^\perp$
 and $\dim D_q^-=q^2-q+1$.
\end{enumerate}
\end{fact}

\begin{fact}[{\cite[Corollary~5.1]{Hiss}}]
\label{fac:unital-binary-rank}
For every odd prime power $q$, $\dim U_q=q(q^2-q+1)$.
\end{fact}

Define the coordinate permutation action of
$\operatorname{Sym}(\mathcal U)$ on $\F_2^{\mathcal U}$ by
$(gc)_P:=c_{g^{-1}P}$ for
$g\in\operatorname{Sym}(\mathcal U)$,
$c\in\F_2^{\mathcal U}$, and $P\in\mathcal U$.

\begin{proposition}\label{prop:unital-dual-graph-code}
For every odd prime power $q$,
\begin{equation}\label{eq:dual-code}
 U_q^\perp=D_q^-.
\end{equation}
Moreover, $S_{p_\infty}(U_q^\perp)=D_q^{\prime-}$, and
$S_P(U_q^\perp)$ is equivalent to $D_q^{\prime-}$ for every
$P\in\mathcal U$.
\end{proposition}
\begin{proof}
For $q\equiv1\pmod4$, the equality follows from
Fact~\ref{fac:unital-graph-codes}~\ref{it:unital-mod-one}.
For $q\equiv3\pmod4$, Fact~\ref{fac:unital-graph-codes}~\ref{it:unital-mod-three} gives
$D_q^-\subseteq U_q^\perp$, and Fact~\ref{fac:unital-binary-rank} gives
$\dim U_q^\perp=q^3+1-q(q^2-q+1)=q^2-q+1=\dim D_q^-$.
The equality at $p_\infty$ follows from \eqref{eq:shortenDqDq'}.
By \cite[\S3.1.6]{BVM} and \cite[\S\S3--4]{Hiss},
$\operatorname{Aut}(\mathcal H_q)=\mathrm{P}\Gamma\mathrm{U}_3(q)$
acts transitively on $\mathcal U$.
Thus, for every $P\in\mathcal U$, there exists
$g\in\operatorname{Aut}(\mathcal H_q)$ such that $g(P)=p_\infty$.
Since $g$ permutes the block incidence vectors,
$g(U_q^\perp)=U_q^\perp$.
Since $(gc)_{p_\infty}=c_P$, $g$ induces an equivalence between
$S_P(U_q^\perp)$ and $S_{p_\infty}(U_q^\perp)$.
\end{proof}

By Proposition~\ref{prop:unital-dual-graph-code}, it suffices to prove
Theorem~\ref{thm:main} for $D_q^-=U_q^\perp$ and
$D_q^{\prime-}=S_{p_\infty}(U_q^\perp)$.
We proceed as follows.
\begin{itemize}
 \item In \S~\ref{sec:code-preliminaries}, we collect results on
triply even binary codes, their maximality, and their extensions.
 \item In \S~\ref{sec:necessary-conditions}, we show that if either
 $D_q^\varepsilon$ or $D_q^{\prime\varepsilon}$ is triply even, then
 $q\equiv7\pmod8$ and $\varepsilon=-$.
 In particular, neither $D_q^+$ nor $D_q^{\prime+}$ can be maximal
 triply even.
 \item In \S~\ref{sec:triply-even}, we prove the converse by showing
 that $D_q^-$ and $D_q^{\prime-}$ are triply even when $q\equiv7\pmod8$.
 \item In \S~\ref{sec:maximality}, we show that when $q\equiv7\pmod8$,
 $D_q^-$ and $D_q^{\prime-}$ are also maximal.
 \item In \S~\ref{sec:non-doubling}, we show that
 when $q\equiv7\pmod8$, neither $U_q^\perp$ nor $S_P(U_q^\perp)$
 arises from either doubling construction, completing the proof of
 Theorem~\ref{thm:main}.
\end{itemize}

\section[Preliminaries on triply even binary codes]
{Preliminaries on triply even binary codes}\label{sec:code-preliminaries}
We collect general results used to determine whether a binary linear code
is triply even and whether it is maximal.

For a finite set $\Omega$ and $c,d\in\F_2^\Omega$, define
$c*d:=(c_\omega d_\omega)_{\omega\in\Omega}$ and
$\langle c,d\rangle:=\sum_{\omega\in\Omega}c_\omega d_\omega$.
For binary linear codes $C,D\subseteq\F_2^\Omega$, put
$C*D:=\langle c*d\mid c\in C,\ d\in D\rangle_{\F_2}$.

\begin{lemma}[{\cite[Lemma~1]{BetsumiyaMunemasa}}]\label{lem:generator-criterion}
Let $C=\langle c_1,\ldots,c_m\rangle_{\F_2}\subseteq\F_2^\Omega$.
Then $C$ is a triply even binary code if and only if
the following three conditions hold.
\begin{enumerate}[label=\textup{(G\arabic*)}]
 \item $\wt(c_i)\equiv0\pmod8$ for all $i$.
 \item $\wt(c_i*c_j)\equiv0\pmod4$ for all $i<j$.
 \item $\wt(c_i*c_j*c_k)\equiv0\pmod2$ for all $i<j<k$.
\end{enumerate}
\end{lemma}

We also use the following sufficient condition for maximality.

\begin{proposition}[{\cite[Lemmas~3, 8]{BetsumiyaMunemasa}}]\label{prop:triply-even-square-maximal}
Let $C\subseteq\F_2^\Omega$ be a triply even binary code.
Then the following hold.
\begin{enumerate}[label=\textup{(M\arabic*)}]
 \item $C*C\subseteq C^\perp$.
 \item If $C*C=C^\perp$, then $C$ is a maximal triply even binary code.
\end{enumerate}
\end{proposition}

\begin{proposition}\label{lem:extension-equivalence}
Let $n\ge1$ and $r\ge0$ be integers with $n+r\equiv0\pmod8$,
and let $C\subseteq\F_2^n$ be a binary linear code.
Let $\tau:\F_2^n\to\F_2^{n+r}$ append $r$ zero coordinates.
Define $C^+:=\langle1_{n+r},\tau(C)\rangle_{\F_2}$.
Then $C$ is a triply even binary code if and only if $C^+$ is.
\end{proposition}
\begin{proof}
Every codeword of $C^+$ has the form $\tau(c)$ or $1_{n+r}+\tau(c)$
for some $c\in C$, with weight $\wt(c)$ or $n+r-\wt(c)$, respectively.
Since $8\mid n+r$, the assertion follows.
\end{proof}

\begin{proposition}\label{lem:extension-maximality}
In Proposition~\ref{lem:extension-equivalence}, suppose that $r=1$.
Then $C$ is a maximal triply even binary code if and only if $C^+$ is.
\end{proposition}
\begin{proof}
By Proposition~\ref{lem:extension-equivalence}, we may assume that
$C$ and $C^+$ are triply even binary codes.

Suppose first that $C$ is maximal, and let $E$ be a triply even
binary code such that $C^+\subseteq E\subseteq\F_2^{n+1}$.
The shortened code
$E_0:=\{x\in\F_2^n\mid\tau(x)\in E\}$
is a triply even binary code satisfying
$C\subseteq E_0\subseteq\F_2^n$, and hence $E_0=C$.
Since $1_{n+1}\in C^+\subseteq E$, every $e\in E$ satisfies
$e+e_{n+1}1_{n+1}\in\tau(E_0)$. Hence
$E=\langle1_{n+1}\rangle_{\F_2}\oplus\tau(E_0)
  =\langle1_{n+1}\rangle_{\F_2}\oplus\tau(C)=C^+$.
Thus $C^+$ is maximal.

Conversely, suppose that $C^+$ is maximal, and let $F$ be a triply even
binary code such that $C\subseteq F\subseteq\F_2^n$.
By Proposition~\ref{lem:extension-equivalence},
$F^+:=\langle1_{n+1},\tau(F)\rangle_{\F_2}$ is triply even.
Since $C^+\subseteq F^+\subseteq\F_2^{n+1}$, we have $F^+=C^+$.
Shortening gives $F=C$, and hence $C$ is maximal.
\end{proof}

\begin{remark}\label{remark:rgt1}
Let
\[
 C_{14}:=\langle
 \mathtt{11110011000011},\,
 \mathtt{11001111001100},\,
 \mathtt{00111111110000}
 \rangle_{\F_2}.
\]
Then $C_{14}$ is a maximal triply even $[14,3,8]$ code, whereas its
extension $C_{14}^+$ for $r=2$ is a triply even $[16,4,8]$ code
properly contained in the triply even $[16,5,8]$ code
$C_{16}':=\langle C_{14}^+,\mathtt{1010101010101010}\rangle_{\F_2}$.
Thus Proposition~\ref{lem:extension-maximality} does not hold for $r\geq2$.
\end{remark}

\section[Necessary conditions]
{Necessary conditions for
\texorpdfstring{$D_q^\varepsilon$ and $D_q^{\prime\varepsilon}$}{the two codes}
to be triply even}\label{sec:necessary-conditions}

In this section, we give necessary conditions for
$D_q^\varepsilon$ or $D_q^{\prime\varepsilon}$ to be a triply even binary code.
Applying Lemma~\ref{lem:generator-criterion} to the rows of the adjacency matrix
gives the following.

\begin{corollary}\label{cor:unital-generator-criterion}
The code $D_q^{\prime\varepsilon}$ is a triply even binary code if and only if
all of the following conditions hold.
\begin{enumerate}[label=\textup{(A\arabic*)}]
 \item For every $P\in\mathcal U'$,
 $\wt(r_P^\varepsilon)\equiv0\pmod8$.
 \item For all distinct $P,Q\in\mathcal U'$,
 $\wt(r_P^\varepsilon*r_Q^\varepsilon)\equiv0\pmod4$.
 \item For all distinct $P,Q,R\in\mathcal U'$,
 $\wt(r_P^\varepsilon*r_Q^\varepsilon*r_R^\varepsilon)\equiv0\pmod2$.
\end{enumerate}
\end{corollary}

The complement of an $\srg(v,k,\lambda,\mu)$ with $0<k<v-1$ is an
$\srg(v,v-k-1,v-2k+\mu-2,v-2k+\lambda)$.
Applying this formula to the parameters in \cite[\S8.10.1]{BVM},
we obtain the parameters of $\Gamma_q^-$ and $\Gamma_q^+$ in
Tables~\ref{tab:unital-srg-minus} and~\ref{tab:unital-srg-plus}, respectively.
Both graphs have $v=q^3$ vertices.

\begin{table}[htbp]
\centering
\setlength{\belowcaptionskip}{4pt}
\setlength{\tabcolsep}{4pt}
\caption{Parameters $k,\lambda,\mu$ of $\Gamma_q^-$.}
\label{tab:unital-srg-minus}
\begin{tabular}{cccc}
\toprule
$q\bmod4$ & $k$ & $\lambda$ & $\mu$\\
\midrule
$1$ & $(q-1)(q^2+1)/2$ & $(q-1)^3/4-1$
    & $(q-1)(q^2+1)/4$\\
$3$ & $(q-1)(q+1)^2/2$ & $(q+1)(q^2+2q-5)/4$
    & $(q-1)(q+1)^2/4$\\
\bottomrule
\end{tabular}
\end{table}

\begin{table}[htbp]
\centering
\setlength{\belowcaptionskip}{4pt}
\setlength{\tabcolsep}{4pt}
\caption{Parameters $k,\lambda,\mu$ of $\Gamma_q^+$.}
\label{tab:unital-srg-plus}
\begin{tabular}{cccc}
\toprule
$q\bmod4$ & $k$ & $\lambda$ & $\mu$\\
\midrule
$1$ & $(q-1)(q+1)^2/2$ & $(q+1)(q^2+2q-5)/4$
    & $(q-1)(q+1)^2/4$\\
$3$ & $(q-1)(q^2+1)/2$ & $(q-1)^3/4-1$
    & $(q-1)(q^2+1)/4$\\
\bottomrule
\end{tabular}
\end{table}

\begin{lemma}\label{lem:srg-row-weights}
Let $(v,k,\lambda,\mu)$ be the parameters of $\Gamma_q^\varepsilon$. Then
\begin{equation}\label{eq:srg-A12}
 \textup{(A1), (A2)} \text{ in Corollary~\ref{cor:unital-generator-criterion}}\quad\Longleftrightarrow\quad
 8\mid k,\quad4\mid\lambda,\quad4\mid\mu.
\end{equation}
\end{lemma}
\begin{proof}
Since $0<k<v-1$, both adjacent and nonadjacent pairs of distinct vertices exist.
The assertion follows from $|N(P)|=k$ and \eqref{eq:srgcondition}.
\end{proof}

\Needspace{6\baselineskip}
\begin{proposition}\label{prop:A12}
The code $D_q^{\prime\varepsilon}$ satisfies \textup{(A1)} and \textup{(A2)}\text{ in Corollary~\ref{cor:unital-generator-criterion}}
if and only if $q\equiv7\pmod8$ and $\varepsilon=-$.
\end{proposition}
\begin{proof}
First suppose that $\varepsilon=-$. By Table~\ref{tab:unital-srg-minus},
if $q\equiv1\pmod4$, then $\lambda=(q-1)^3/4-1\equiv-1\pmod4$,
and hence $4\nmid\lambda$.
If $q\equiv3\pmod4$, then $q^2+2q-5\equiv2\pmod4$,
and hence $\lambda=(q+1)(q^2+2q-5)/4$ satisfies
$4\mid\lambda\iff8\mid(q+1)$.
Thus, by \eqref{eq:srg-A12}, if $D_q^{\prime-}$ satisfies
\textup{(A1)} and \textup{(A2)}, then $q\equiv7\pmod8$.
Conversely, if $q\equiv7\pmod8$, then Table~\ref{tab:unital-srg-minus} gives
$8\mid k$, $4\mid\lambda$, and $4\mid\mu$.
Hence \textup{(A1)} and \textup{(A2)} hold by \eqref{eq:srg-A12}.

Next suppose that $\varepsilon=+$. By Table~\ref{tab:unital-srg-plus},
if $q\equiv1\pmod4$, then $\lambda=(q+1)(q^2+2q-5)/4$ is odd,
whereas if $q\equiv3\pmod4$, then $\lambda=(q-1)^3/4-1\equiv1\pmod4$.
In either case, $4\nmid\lambda$.
Thus, by \eqref{eq:srg-A12}, $D_q^{\prime+}$ does not satisfy
\textup{(A1)} and \textup{(A2)} simultaneously.
\end{proof}

\begin{proposition}\label{prop:necessary-TEC}
\begin{equation}\label{eq:necessary-TEC}
 D_q^\varepsilon\text{ is triply even}
 \Longleftrightarrow
 D_q^{\prime\varepsilon}\text{ is triply even}
 \Longrightarrow
 q\equiv7\pmod8\text{ and }\varepsilon=-.
\end{equation}
\end{proposition}
\begin{proof}
The two implications from left to right follow from shortening and
Proposition~\ref{prop:A12}, respectively.
If $D_q^{\prime\varepsilon}$ is a triply even binary code, then
$q\equiv7\pmod8$, and hence $8\mid q^3+1$.
Proposition~\ref{lem:extension-equivalence} therefore implies that
$D_q^\varepsilon$ is also a triply even binary code.
\end{proof}

\section[Sufficient conditions]
{Sufficient conditions for
\texorpdfstring{$D_q^\varepsilon$ and $D_q^{\prime\varepsilon}$}{the two codes}
to be triply even}\label{sec:triply-even}

\begin{remark}\label{rem:reduction-A3}
By Proposition~\ref{prop:graph-codes-qeven},
Corollary~\ref{cor:unital-generator-criterion},
Proposition~\ref{prop:A12}, and \eqref{eq:necessary-TEC},
to prove that $D_q^-$ and $D_q^{\prime-}$ are triply even
binary codes when $q\equiv7\pmod8$,
it suffices to show that
\begin{equation}\label{eq:A3-goal}
 q\equiv7\pmod8
 \Longrightarrow
 D_q^{\prime-}\text{ satisfies \textup{(A3)}}.
\end{equation}
\end{remark}

In what follows, it suffices to assume that $q\equiv7\pmod8$,
but for results valid for a wider range of $q$,
we specify that range in each statement.

\subsection{Preparations}\label{subsec:preparations-A3}

\begin{definition}\label{def:rho-vector}
Let $q$ be an odd prime power and $\varepsilon\in\{+,-\}$.
For distinct $P,Q\in\mathcal U$, define $\rho_{PQ}^\varepsilon\in\F_2^{\mathcal U}$ by
\begin{equation}\label{eq:defiofrho}
  (\rho_{PQ}^\varepsilon)_R=
 \begin{cases}
  1,&R\notin\{P,Q\},\ \{P,Q,R\}\in\mathcal T^\varepsilon,\\
  0,&\text{otherwise}
 \end{cases}
 \qquad(R\in\mathcal U).
\end{equation}
\end{definition}

\Needspace{10\baselineskip}
\begin{lemma}\label{lem:rho}
Let $q$ be an odd prime power and $\varepsilon\in\{+,-\}$.
For distinct $P,Q,R\in\mathcal U$, we have
\begin{equation}\label{eq:rho}
 \rho_{QR}^\varepsilon=
 \begin{cases}
  \rho_{PQ}^\varepsilon+\rho_{PR}^\varepsilon,
    &\{P,Q,R\}\notin\mathcal T^\varepsilon,\\
  \rho_{PQ}^\varepsilon+\rho_{PR}^\varepsilon+1_{q^3+1},
    &\{P,Q,R\}\in\mathcal T^\varepsilon.
 \end{cases}
\end{equation}
Moreover,
\begin{equation}\label{eq:D}
 D_q^\varepsilon=\langle1_{q^3+1},\rho_{PQ}^\varepsilon\mid P,Q\in\mathcal U,\ P\ne Q\rangle_{\F_2}.
\end{equation}
\end{lemma}
\begin{proof}
For every $S\in\mathcal U$, we have
\[
 (\rho_{PQ}^\varepsilon)_S+(\rho_{PR}^\varepsilon)_S
 +(\rho_{QR}^\varepsilon)_S=(\rho_{PQ}^\varepsilon)_R.
\]
For $S\notin\{P,Q,R\}$, this follows from the definition of a two-graph.
For $S\in\{P,Q,R\}$, it follows directly from \eqref{eq:defiofrho}.
Thus \eqref{eq:rho} holds.

Since $\iota(r_P^\varepsilon)=\rho_{p_\infty P}^\varepsilon$, we can write
$D_q^\varepsilon=\langle1_{q^3+1},\rho_{p_\infty P}^\varepsilon
\mid P\in\mathcal U'\rangle_{\F_2}$.
Taking $P=p_\infty$ in \eqref{eq:rho} gives
$\rho_{QR}^\varepsilon\in D_q^\varepsilon$ for distinct
$Q,R\in\mathcal U'$, proving \eqref{eq:D}.
\end{proof}

For an odd prime power $q$, the group of matrices preserving
the form $h$ in \eqref{eq:hermitian-form} is
$\mathrm{GU}_3(q)=
 \{g\in\mathrm{GL}(V)\mid h(gu,gv)=h(u,v)\ \ (u,v\in V)\}$,
and we denote its projective image by $G:=\PGU_3(q)$.
By \cite[\S3.1.6]{BVM},
$
 \operatorname{Aut}(\mathcal H_q)
 :=\{g\in\operatorname{Sym}(\mathcal U)\mid
       g\mathcal B=\mathcal B\}
 =\mathrm{P}\Gamma\mathrm{U}_3(q)
$.
Hence $G\le\mathrm{P}\Gamma\mathrm{U}_3(q)$ acts as a group of
automorphisms of $\mathcal H_q$.

For every odd prime power $q$, the group $G$ acts doubly transitively on
$\mathcal U$ \cite[\S11.2, Table~11.1]{BVM}.
That is, for $P_1,P_2,Q_1,Q_2\in\mathcal U$ with
$P_1\ne P_2$ and $Q_1\ne Q_2$,
\begin{equation}\label{eq:unitary-2transitive}
 \exists g\in G\ \text{s.t.}\quad (gP_1,gP_2)=(Q_1,Q_2).
\end{equation}

By \cite[\S8.10.1]{BVM}, we have $g\mathcal T^\varepsilon=\mathcal T^\varepsilon$.
Hence \eqref{eq:defiofrho}, \eqref{eq:D}, and $g(1_{q^3+1})=1_{q^3+1}$ give,
for distinct $P,Q\in\mathcal U$ and $\varepsilon\in\{+,-\}$,
\begin{equation}\label{eq:G-invariance}
 g\rho_{PQ}^\varepsilon=\rho_{gP,gQ}^\varepsilon,\qquad
 gD_q^\varepsilon=D_q^\varepsilon\qquad(g\in G).
\end{equation}
Thus $D_q^\varepsilon$ is a $G$-invariant code.

For every odd prime power $q$, define the homomorphism
\[
 \pi_2:\Z^{\mathcal U}\longrightarrow\F_2^{\mathcal U},
 \qquad (z_P)_{P\in\mathcal U}\longmapsto(z_P\bmod2)_{P\in\mathcal U}.
\]
For $c\in\F_2^{\mathcal U}$, let
$\widehat c\in\{0,1\}^{\mathcal U}\subseteq\Z^{\mathcal U}$
be the unique vector satisfying $\pi_2(\widehat c)=c$.
Let
$U_q^{\Z}:=\langle\widehat{\one_b}\mid b\in\mathcal B\rangle_{\Z}
 \subseteq\Z^{\mathcal U}$
be the lattice generated by the integral incidence vectors of the blocks.
For $g\in G$, $z\in\Z^{\mathcal U}$, and $P\in\mathcal U$,
we also define $(gz)_P:=z_{g^{-1}P}$.

\begin{lemma}\label{lem:integral-action}
Let $q$ be an odd prime power. For every $g\in G$ and
distinct $P,Q\in\mathcal U$, we have
$\widehat{\rho_{PQ}^-}\in U_q^{\Z}
\iff\widehat{\rho_{gP,gQ}^-}\in U_q^{\Z}$.
\end{lemma}
\begin{proof}
By \eqref{eq:G-invariance}, we have
$g\widehat{\rho_{PQ}^-}
=\widehat{g\rho_{PQ}^-}
=\widehat{\rho_{gP,gQ}^-}$.
Since $g\mathcal B=\mathcal B$,
$gU_q^{\Z}
=\langle\widehat{\one_{gb}}\mid b\in\mathcal B\rangle_{\Z}
=U_q^{\Z}$.
Hence the assertion follows.
\end{proof}

\begin{remark}\label{rem:pair-reduction}
By double transitivity \eqref{eq:unitary-2transitive},
for any distinct $P,Q\in\mathcal U$, there exists $g\in G$
s.t.\ $gP=p_\infty$ and $gQ=\langle(0,0,1)\rangle$.
Thus, by Lemma~\ref{lem:integral-action}, to prove
$\widehat{\rho_{PQ}^-}\in U_q^{\Z}$ for all distinct $P,Q\in\mathcal U$,
it suffices to consider $P=p_\infty$ and $Q=\langle(0,0,1)\rangle$.
\end{remark}

\begin{lemma}\label{lem:block-decomposition}
Let $q$ be an odd prime power.
For each $a\in\F_{q^2}$ with $a+a^q\ne0$, define
\[
\begin{aligned}
 b_1&:=\mathcal U\cap
 \{\langle(X,Y,Z)\rangle\in\mathrm{PG}(V)\mid Y=0\},\\
 b_2(a)&:=\mathcal U\cap
 \{\langle(X,Y,Z)\rangle\in\mathrm{PG}(V)\mid X=aZ\}.
\end{aligned}
\]
Then $b_1,b_2(a)\in\mathcal B$, and
\begin{equation}\label{eq:unital-block-decomposition}
 \mathcal U=b_1\sqcup
 \bigsqcup_{\substack{a\in\F_{q^2}\\a+a^q\ne0}}b_2(a).
\end{equation}
\end{lemma}
\begin{proof}
By \eqref{eq:unital-affine-decomposition}, we have
\[
\begin{aligned}
 b_1&=\{p_\infty\}\sqcup
 \{\langle(x,0,1)\rangle\mid
 x\in\F_{q^2},\ x+x^q=0\},\\
 b_2(a)&=\{\langle(a,y,1)\rangle\mid
 y\in\F_{q^2}^{\times},\ y^{q+1}=a+a^q\}.
\end{aligned}
\]
These expressions give \eqref{eq:unital-block-decomposition}.
It remains to show that $b_1,b_2(a)\in\mathcal B$.

Since $\{p_\infty,\langle(0,0,1)\rangle\}\subseteq b_1$,
we have $|b_1|\ge2$.
By Fact~\ref{fac:unital-lines}, the corresponding projective line
is a secant, and hence $b_1\in\mathcal B$.

The relative norm map
$\F_{q^2}^{\times}\longrightarrow\F_q^{\times}$,
$y\longmapsto y^{q+1}$, is surjective.
Since $a+a^q\in\F_q^{\times}$, we may choose
$y_0\in\F_{q^2}^{\times}$ s.t.\ $y_0^{q+1}=a+a^q$.
As $q$ is odd, we have $y_0\ne-y_0$ and
$(-y_0)^{q+1}=y_0^{q+1}=a+a^q$.
Thus $\langle(a,y_0,1)\rangle$ and $\langle(a,-y_0,1)\rangle$
are distinct points of $b_2(a)$.
By Fact~\ref{fac:unital-lines}, the corresponding projective line
is also a secant, and hence $b_2(a)\in\mathcal B$.
\end{proof}

\begin{proposition}\label{prop:lifts}
Suppose that $q\equiv3\pmod4$. For any distinct $P,Q\in\mathcal U$,
we have
$\widehat{1_{q^3+1}},\widehat{\rho_{PQ}^-},
\widehat{\rho_{PQ}^-+1_{q^3+1}}\in U_q^{\Z}$.
\end{proposition}
\begin{proof}
First, Lemma~\ref{lem:block-decomposition} gives
$b_1,b_2(a)\in\mathcal B$.
Thus \eqref{eq:unital-block-decomposition} and the definition of
$U_q^{\Z}$ give
\[
 \widehat{1_{q^3+1}}
 =\widehat{\one_{b_1}}+
 \sum_{\substack{a\in\F_{q^2}\\a+a^q\ne0}}
 \widehat{\one_{b_2(a)}}\in U_q^{\Z}.
\]

By Remark~\ref{rem:pair-reduction}, to prove
$\widehat{\rho_{PQ}^-}\in U_q^{\Z}$, it suffices to consider
$P=p_\infty$ and $Q=\langle(0,0,1)\rangle$.
For $R=\langle(x,y,1)\rangle\in\mathcal U\setminus\{P,Q\}$,
choose the representatives
$u_P:=(1,0,0)$, $u_Q:=(0,0,1)$, and $u_R:=(x,y,1)$.
By \eqref{eq:hermitian-form},
\[
 h(u_P,u_Q)\,h(u_Q,u_R)\,h(u_R,u_P)
 =1\cdot x\cdot1=x.
\]
Hence the definition of $\mathcal T^-$ and \eqref{eq:defiofrho} give
\[
\begin{aligned}
 R\in\supp(\rho_{PQ}^-)
 &\iff(\rho_{PQ}^-)_R=1\\
 &\iff\{P,Q,R\}\in\mathcal T^-\\
 &\iff x\text{ is a nonsquare in }\F_{q^2}.
\end{aligned}
\]

Since $q\equiv3\pmod4$, every nonsquare $a\in\F_{q^2}^{\times}$
satisfies $a+a^q\ne0$ \cite[\S8.10.1]{BVM}.
Thus \eqref{eq:unital-affine-decomposition} and
Lemma~\ref{lem:block-decomposition} give
\[
\begin{aligned}
 \supp(\rho_{PQ}^-)
 &=\{\langle(x,y,1)\rangle\in\mathcal U
       \mid x\text{ is nonsquare}\}\\
 &=\bigsqcup_{\substack{a\in\F_{q^2}^{\times}\\a\text{ nonsquare}}}
   \{\langle(a,y,1)\rangle\mid
     y\in\F_{q^2},\ y^{q+1}=a+a^q\}\\
 &=\bigsqcup_{\substack{a\in\F_{q^2}^{\times}\\a\text{ nonsquare}}}
   b_2(a).
\end{aligned}
\]
Since this union is disjoint and $b_2(a)\in\mathcal B$, we obtain
\[
 \widehat{\rho_{PQ}^-}
 =\sum_{\substack{a\in\F_{q^2}^{\times}\\a\text{ nonsquare}}}
 \widehat{\one_{b_2(a)}}\in U_q^{\Z}.
\]
By Remark~\ref{rem:pair-reduction}, it follows that
$\widehat{\rho_{PQ}^-}\in U_q^{\Z}$ for all distinct
$P,Q\in\mathcal U$.
Moreover,
$\widehat{\rho_{PQ}^-+1_{q^3+1}}
=\widehat{1_{q^3+1}}-\widehat{\rho_{PQ}^-}\in U_q^{\Z}$.
\end{proof}

\subsection{Proof of condition (A3)}\label{subsec:condition-A3}

For every odd prime power $q$, it follows from
\cite[Conjecture~2.2, Corollary~7.2]{Hiss} that
\begin{equation}\label{eq:Hiss}
 \Z^{\mathcal U}/U_q^{\Z}\simeq
 \bigl(\Z/(q+1)\Z\bigr)^{q^2-q+1}.
\end{equation}

By the definition of $\pi_2$,
$
 \ker\pi_2
 =\{z\in\Z^{\mathcal U}\mid
      z_P\in2\Z\text{ for all }P\in\mathcal U\}
 =2\Z^{\mathcal U}$.
Together with $\pi_2(U_q^{\Z})=U_q$, we obtain
\begin{equation}\label{eq:block-code-preimage}
 \pi_2^{-1}(U_q)=U_q^{\Z}+2\Z^{\mathcal U}.
\end{equation}

\begin{lemma}\label{lem:integral-reduction}
Suppose that $q\equiv3\pmod4$. For every $z\in\Z^{\mathcal U}$,
\begin{equation}\label{eq:A3-integral-reduction}
 2z\in U_q^{\Z}\Longrightarrow\pi_2(z)\in U_q.
\end{equation}
\end{lemma}
\begin{proof}
Suppose that $2z\in U_q^{\Z}$.
Write $\bar z:=z+U_q^{\Z}\in\Z^{\mathcal U}/U_q^{\Z}$,
and let $(a_1,\ldots,a_{q^2-q+1})$ be its image
under the isomorphism in \eqref{eq:Hiss}.
Since $2\bar z=0$, we have $2a_i=0$, and hence
$a_i\in\{0,(q+1)/2\}$ in $\Z/(q+1)\Z$
for every $1\le i\le q^2-q+1$.
As $4\mid q+1$, for each $i$ we may choose
$b_i\in\Z/(q+1)\Z$ s.t.\ $2b_i=a_i$.
Let $\bar w=w+U_q^{\Z}\in\Z^{\mathcal U}/U_q^{\Z}$
be the coset corresponding to $(b_1,\ldots,b_{q^2-q+1})$
under \eqref{eq:Hiss}. Then $\bar z=2\bar w$.
Thus $z-2w\in U_q^{\Z}$, and
\[
 z=(z-2w)+2w
 \in U_q^{\Z}+2\Z^{\mathcal U}
 \overset{\eqref{eq:block-code-preimage}}{=}\pi_2^{-1}(U_q).
\]
Hence $\pi_2(z)\in U_q$.
\end{proof}

\begin{proposition}\label{prop:A3}
If $q\equiv3\pmod4$, then $D_q^{\prime-}$ satisfies \textup{(A3)}.
\end{proposition}
\begin{proof}
By the definitions and \eqref{eq:defiofDqDq'}, we have
$\rho_{p_\infty T}^-=\iota(r_T^-)\in D_q^-$ for every $T\in\mathcal U'$.
For distinct $P,Q\in\mathcal U'$, \eqref{eq:rho} gives
$\rho_{p_\infty P}^-+\rho_{p_\infty Q}^-
\in\{\rho_{PQ}^-,\rho_{PQ}^-+1_{q^3+1}\}$.
Computing coordinatewise over $\Z$ and applying
Proposition~\ref{prop:lifts}, we obtain
\begin{equation}\label{eq:A3-double-product}
 2\widehat{\rho_{p_\infty P}^-*\rho_{p_\infty Q}^-}
 =\widehat{\rho_{p_\infty P}^-}
  +\widehat{\rho_{p_\infty Q}^-}
  -\widehat{\rho_{p_\infty P}^-+\rho_{p_\infty Q}^-}
 \in U_q^{\Z}.
\end{equation}

Applying Lemma~\ref{lem:integral-reduction} to
$z=\widehat{\rho_{p_\infty P}^-*\rho_{p_\infty Q}^-}$,
using \eqref{eq:A3-double-product} and \eqref{eq:dual-code}, gives
\begin{equation}\label{eq:A3-pair-dual}
 \rho_{p_\infty P}^-*\rho_{p_\infty Q}^-
 \in U_q=(D_q^-)^\perp.
\end{equation}

Finally, take distinct $P,Q,R\in\mathcal U'$.
Since $\iota$ appends a zero coordinate, it satisfies
$\wt(\iota(c))=\wt(c)$ and
$\iota(c*d)=\iota(c)*\iota(d)$.
The definition of the inner product also gives
$\wt(c*d)=|\supp(c)\cap\supp(d)|
\equiv\langle c,d\rangle\pmod2$.
Since $\rho_{p_\infty R}^-=\iota(r_R^-)\in D_q^-$,
\eqref{eq:A3-pair-dual} and the definition of the dual code yield
\[
\begin{aligned}
 \wt(r_P^-*r_Q^-*r_R^-)
 &=
 \wt(\rho_{p_\infty P}^-*\rho_{p_\infty Q}^-*
                         \rho_{p_\infty R}^-)\\
 &\equiv
 \langle\rho_{p_\infty P}^-*\rho_{p_\infty Q}^-,
        \rho_{p_\infty R}^-\rangle\overset{\eqref{eq:A3-pair-dual}}{=}0\pmod2.
\end{aligned}
\]
Thus \textup{(A3)} holds.
\end{proof}

\begin{proposition}\label{prop:graph-TEC-sufficiency}
If $q\equiv7\pmod8$, then $D_q^-$ and $D_q^{\prime-}$
are triply even binary codes.
\end{proposition}
\begin{proof}
Proposition~\ref{prop:A3} establishes \eqref{eq:A3-goal}.
The assertion therefore follows from Remark~\ref{rem:reduction-A3}.
\end{proof}

\section[Maximality]
{Maximality of \texorpdfstring{$D_q^-$ and $D_q^{\prime-}$}{the two codes}
for \texorpdfstring{$q\equiv7\pmod8$}{q congruent to 7 modulo 8}}\label{sec:maximality}

\begin{remark}\label{rem:reduction-M2}
Suppose that $q\equiv7\pmod8$.
By \cite[Proposition~5.2\textup{(a)}]{BWH},
$\dim D_q^-=q^2-q+1$.
Since
$D_q^-=\langle1_{q^3+1}\rangle_{\F_2}\oplus\iota(D_q^{\prime-})$,
we obtain $\dim D_q^{\prime-}=\dim D_q^--1=q^2-q$.
The lengths of $D_q^-$ and $D_q^{\prime-}$ are
$q^3+1$ and $q^3$, respectively.
It remains to prove that both codes are maximal triply even.

By Proposition~\ref{prop:graph-TEC-sufficiency},
Proposition~\ref{prop:triply-even-square-maximal} \textup{(M1)},
and \eqref{eq:dual-code}, we have
$D_q^-*D_q^-\subseteq(D_q^-)^\perp=U_q$.
Since $8\mid q^3+1$,
Proposition~\ref{prop:triply-even-square-maximal} \textup{(M2)}
and Proposition~\ref{lem:extension-maximality} show that,
to prove that $D_q^-$ and $D_q^{\prime-}$ are maximal triply even,
it suffices to establish
\begin{equation}\label{eq:M2-goal}
 q\equiv7\pmod8
 \Longrightarrow
 (D_q^-)^\perp=U_q\subseteq D_q^-*D_q^-.
\end{equation}
\end{remark}

In what follows, it suffices to assume that $q\equiv7\pmod8$,
but for results valid for a wider range of $q$,
we specify that range in each statement.

Let $C\subseteq\F_2^\Omega$ be an $[N,K]$ binary linear code.
Taking $t=1$ in
\cite[Corollary~2.36, \textup{(ii)}$\Leftrightarrow$\textup{(iv)}]{Randriambololona}
gives the following equivalence:
\begin{equation}\label{eq:disjoint-support-basis}
\begin{aligned}
 C*C=C\iff{}&\exists\,c_1,\ldots,c_K\in C\ \text{s.t.}\\
 &C=\langle c_1,\ldots,c_K\rangle_{\F_2},\quad
 \supp(c_i)\cap\supp(c_j)=\varnothing\ (i\ne j).
\end{aligned}
\end{equation}
Since $\dim C=K$, the vectors $c_1,\ldots,c_K$ on the
right-hand side form a basis of $C$.

\begin{proposition}\label{prop:2transitive-square-strict}
Let $\mathcal G$ be a doubly transitive permutation group on a set
$\Omega$ of size $N$, and let $C\subseteq\F_2^{\Omega}$ be a
$\mathcal G$-invariant $[N,K]$ binary linear code.
If $1<K<N$, then $C\subsetneq C*C$.
\end{proposition}
\begin{proof}
Since $C$ is a binary linear code, every $c\in C$ satisfies $c=c*c$,
and hence $C\subseteq C*C$.
Suppose, for a contradiction, that $C*C=C$.
By \eqref{eq:disjoint-support-basis}, we may choose a basis
$c_1,\ldots,c_K$ of $C$ s.t.\
$\supp(c_i)\cap\supp(c_j)=\varnothing$ for $i\ne j$.

Since $c_1\ne0_N$, fix $\omega\in\supp(c_1)$.
For every $c=\sum_{i=1}^K a_i c_i\in C$ and
$\omega'\in\supp(c_1)$, we have
$(c_1)_\omega=(c_1)_{\omega'}=1$ and
$(c_i)_\omega=(c_i)_{\omega'}=0$ for $i\ne1$. Thus
\begin{equation}\label{eq:same-support-coordinates}
 c_\omega=a_1=c_{\omega'}.
\end{equation}

We first show that $|\supp(c_1)|=1$.
Suppose that $|\supp(c_1)|\ge2$ and take
$\omega'\in\supp(c_1)\setminus\{\omega\}$.
Since $K>1$, we may choose
$\mu\in\supp(c_2)\subseteq\Omega\setminus\supp(c_1)$.
By double transitivity, there exists $g\in\mathcal G$
s.t.\ $(g\omega,g\mu)=(\omega,\omega')$.
Since $C$ is $\mathcal G$-invariant, we have $gc_1\in C$, and hence
\[
 1
 =(c_1)_\omega
  =(gc_1)_{g\omega}
  =(gc_1)_\omega
 \overset{\eqref{eq:same-support-coordinates}}{=}
  (gc_1)_{\omega'}
  =(gc_1)_{g\mu}
  =(c_1)_\mu
  =0,
\]
a contradiction. Therefore, $\supp(c_1)=\{\omega\}$.

For each $\nu\in\Omega$, define the standard basis vector
$e_\nu\in\F_2^\Omega$ by
\[
 (e_\nu)_\eta:=
 \begin{cases}
  1,&\eta=\nu,\\
  0,&\eta\ne\nu
 \end{cases}
 \qquad(\eta\in\Omega).
\]
Then $c_1=e_\omega$.
For any $\nu\in\Omega$, transitivity gives $g_\nu\in\mathcal G$
s.t.\ $g_\nu\omega=\nu$.
Since $\supp(c_1)=\{\omega\}$, for every coordinate $\eta\in\Omega$,
\[
 (g_\nu c_1)_\eta
 =(c_1)_{g_\nu^{-1}\eta}
 =
 \begin{cases}
  1,&\eta=\nu,\\
  0,&\eta\ne\nu
 \end{cases}
 =(e_\nu)_\eta.
\]
Thus $e_\nu=g_\nu c_1\in C$ by the $\mathcal G$-invariance of $C$.
Consequently,
\[
 \F_2^\Omega
 =\langle e_\nu\mid\nu\in\Omega\rangle_{\F_2}
 \subseteq C\subseteq\F_2^\Omega,
\]
contrary to $K=\dim C<N=|\Omega|$.
\end{proof}

\begin{corollary}\label{cor:unital-square-strict}
If $q\equiv3\pmod4$, then $D_q^-*D_q^-$ is $G$-invariant and
\[
 \langle1_{q^3+1}\rangle_{\F_2}\subseteq D_q^-\subsetneq D_q^-*D_q^-
 \subseteq\langle1_{q^3+1}\rangle_{\F_2}^{\perp}.
\]
\end{corollary}
\begin{proof}
Since $D_q^-$ is $G$-invariant by \eqref{eq:G-invariance},
$D_q^-*D_q^-$ is also $G$-invariant. As $G$ acts doubly transitively on $\mathcal U$
by \eqref{eq:unitary-2transitive} and
$1<\dim D_q^-=q^2-q+1<|\mathcal U|$,
Proposition~\ref{prop:2transitive-square-strict} gives
$D_q^-\subsetneq D_q^-*D_q^-$.
Since $1_{q^3+1}\in D_q^-$, we have $\langle1_{q^3+1}\rangle_{\F_2}\subseteq D_q^-$.
Finally, $D_q^-\subseteq(D_q^-)^\perp$ by
Fact~\ref{fac:unital-graph-codes}~\ref{it:unital-mod-three}, so
$\langle1_{q^3+1},x*y\rangle=\langle x,y\rangle=0$ for all $x,y\in D_q^-$.
Hence $D_q^-*D_q^-\subseteq\langle1_{q^3+1}\rangle_{\F_2}^{\perp}$.
\end{proof}

\begin{fact}[{\cite[Proposition~6.4]{BWH}}]\label{fac:unital-submodules}
Let $q$ be an odd prime power, and let $C\subseteq\F_2^{\mathcal U}$
be a $G$-invariant binary linear code.
If $\langle1_{q^3+1}\rangle_{\F_2}\subseteq C\subseteq\langle1_{q^3+1}\rangle_{\F_2}^{\perp}$, then
either $U_q\subseteq C$ or $C\subseteq U_q^\perp$.
\end{fact}

\begin{proposition}\label{prop:graph-codes-main}
Let $q$ be a prime power and $\varepsilon\in\{+,-\}$, and suppose
that $D_q^{\prime\varepsilon}$ is nonzero.
The following are equivalent.
\begin{enumerate}[label=\textup{(T\arabic*)},ref=(T\arabic*)]
 \item\label{it:graph-code-triply-even} $D_q^\varepsilon$ is a triply even binary code.
 \item\label{it:shortened-graph-code-triply-even} $D_q^{\prime\varepsilon}$ is a triply even binary code.
 \item\label{it:graph-code-congruence} $q\equiv7\pmod8$ and $\varepsilon=-$.
\end{enumerate}
If these conditions hold, then $D_q^-$ and $D_q^{\prime-}$ are
maximal triply even binary codes with parameters
$[q^3+1,q^2-q+1]$ and $[q^3,q^2-q]$, respectively.
\end{proposition}
\begin{proof}
By Proposition~\ref{prop:graph-codes-qeven}, neither code is a
nonzero triply even code when $q$ is even.
For odd $q$, the equivalence of \ref{it:graph-code-triply-even}--\ref{it:graph-code-congruence} follows
from \eqref{eq:necessary-TEC} and Proposition~\ref{prop:graph-TEC-sufficiency}.

Suppose $q\equiv7\pmod8$ and put $C=D_q^-*D_q^-$.
By Corollary~\ref{cor:unital-square-strict} and \eqref{eq:dual-code},
$C$ is $G$-invariant and
$\langle1_{q^3+1}\rangle_{\F_2}\subseteq U_q^\perp=D_q^-\subsetneq C\subseteq\langle1_{q^3+1}\rangle_{\F_2}^{\perp}$.
Thus Fact~\ref{fac:unital-submodules} gives $U_q\subseteq C$,
and maximality follows from Remark~\ref{rem:reduction-M2}.
\end{proof}

\section{Inequivalence to extended and generalized doublings}
\label{sec:non-doubling}

Throughout this section, we assume that $U_q^\perp$ is triply even,
i.e., that $q\equiv7\pmod8$.
In this case, both $U_q^\perp$ and $S_P(U_q^\perp)$ are maximal
triply even for every $P\in\mathcal U$.
We show that neither code is equivalent to an extended or
generalized doubling of a doubly even binary code.

\begin{remark}\label{rem:reduction-non-doubling}
To show that neither $U_q^\perp$ nor $S_P(U_q^\perp)$ is equivalent
to an extended or generalized doubling of a doubly even binary code,
it suffices to consider generalized doublings by Remark~\ref{rem:reduction-doubling}.
Since $S_P(U_q^\perp)$ has odd length $q^3$, it is not equivalent
to either type of doubling.
It remains to show that $U_q^\perp$ is not equivalent to the
generalized doubling of any doubly even binary code.
\end{remark}

Write $\operatorname{Alt}(\mathcal U)$ for the alternating group on $\mathcal U$.

\begin{fact}\label{fac:unital-involutions}
Let $q\equiv7\pmod8$.
\begin{enumerate}[label=\textup{(F\arabic*)},ref=(F\arabic*)]
\item\label{it:unitary-maximal-subgroup} $N_{\operatorname{Alt}(\mathcal U)}(\mathrm{PSU}_3(q))$
 is the unique maximal subgroup of $\operatorname{Alt}(\mathcal U)$
 containing $\mathrm{PSU}_3(q)$
 \cite[Proposition~5.13 and Table~5]{MorganPraegerZalesski}.
\item\label{it:unitary-normalizer} $N_{\operatorname{Sym}(\mathcal U)}(\mathrm{PSU}_3(q))
 =\mathrm{P}\Gamma\mathrm{U}_3(q)$ \cite[(21)]{IversonMixon}.
\end{enumerate}
\end{fact}

\begingroup
\setlength{\emergencystretch}{2em}
\begin{proposition}\label{prop:psu-even-code-automorphisms}
If $q\equiv7\pmod8$, then
\begin{equation}\label{eq:psu-even-code-automorphisms}
 \mathrm{PSU}_3(q)
 \le \operatorname{Aut}(U_q^\perp)\cap\operatorname{Alt}(\mathcal U)
 \lneq \operatorname{Alt}(\mathcal U).
\end{equation}
\end{proposition}
\begin{proof}
Let $g\in\mathrm{PSU}_3(q)$. Since
$\mathrm{PSU}_3(q)\le\operatorname{Aut}(\mathcal H_q)=\mathrm{P}\Gamma\mathrm{U}_3(q)$,
$g$ permutes the blocks of $\mathcal H_q$. Hence $gU_q=U_q$ and
$g(U_q^\perp)=U_q^\perp$, so $g\in\operatorname{Aut}(U_q^\perp)$.

Since $\mathrm{PSU}_3(q)\le\operatorname{Aut}(\mathcal H_q)
\le\operatorname{Sym}(\mathcal U)$, we define a homomorphism
$\mathrm{PSU}_3(q)\to\{1,-1\}$ by restricting the sign homomorphism
on $\operatorname{Sym}(\mathcal U)$ to $\mathrm{PSU}_3(q)$.
If $\mathrm{PSU}_3(q)$ contained an odd permutation, this map would be
surjective and its kernel would be a normal subgroup of index $2$.
Since $\mathrm{PSU}_3(q)$ is simple, it has no such subgroup.
Hence $\mathrm{PSU}_3(q)\le\operatorname{Alt}(\mathcal U)$.

By \eqref{eq:dual-code} and Proposition~\ref{prop:graph-codes-main},
$U_q^\perp$ is triply even and has dimension $q^2-q+1\ge2$.
Thus we may choose $c\in U_q^\perp\setminus\{0_{q^3+1},1_{q^3+1}\}$.
Since $c$ takes both values on $q^3+1\ge3$ coordinates, there exist
distinct $P,Q,R\in\mathcal U$ such that $c_P=c_Q\ne c_R$.
Let $s=(P\,Q\,R)\in\operatorname{Alt}(\mathcal U)$. Then
\[
 \bigl((c+sc)_P,(c+sc)_Q,(c+sc)_R\bigr)
 =(c_P+c_R,c_Q+c_P,c_R+c_Q)=(1,0,1).
\]
Since $s$ fixes every other coordinate, $\wt(c+sc)=2$.
If $s\in\operatorname{Aut}(U_q^\perp)$, then $c+sc\in U_q^\perp$.
This is a contradiction because $\wt(c+sc)=2$ and $U_q^\perp$ is triply even.
Thus
$s\in\operatorname{Alt}(\mathcal U)\setminus\operatorname{Aut}(U_q^\perp)$,
which proves the strict inclusion in \eqref{eq:psu-even-code-automorphisms}.
\end{proof}
\endgroup

Let $q=p^f\equiv7\pmod8$ with $p$ prime, and let
$\sigma\in\mathrm{P}\Gamma\mathrm{U}_3(q)$ be an involution. Define
\[
 F\colon\mathcal U\longrightarrow\mathcal U,\qquad
 \langle(X,Y,Z)\rangle\longmapsto\langle(X^p,Y^p,Z^p)\rangle.
\]
We have $\mathrm{P}\Gamma\mathrm{U}_3(q)
=\bigsqcup_{i=0}^{2f-1}\mathrm{PGU}_3(q)F^i$.
If $\sigma\in\mathrm{PGU}_3(q)F^i$, then $\sigma^2=1$ gives
$2i\equiv0\pmod{2f}$, giving the two cases $i=0$ and $i=f$.
\begin{itemize}[leftmargin=*,widest={(II)}]
 \item[\textup{(I)}] Assume that $\sigma\in\mathrm{PGU}_3(q)$.
 Let $A=\operatorname{diag}(1,-1,1)$. Since $(-Y)^q(-Y')=Y^qY'$,
 \eqref{eq:hermitian-form} gives $h(Au,Av)=h(u,v)$ for all $u,v\in V$.
 Thus $[A]$ is an involution in $\mathrm{PGU}_3(q)$, and $\sigma$ is conjugate to $[A]$
 in $\mathrm{PGU}_3(q)$ by \cite[Lemma~2.2(ii)]{KantorONanSeitz}.

 \item[\textup{(II)}] Assume that $\sigma\in\mathrm{PGU}_3(q)F^f$.
 Applying \cite[Lemma~10(i)]{GuestLevy} with $n=3$ and
 $\varepsilon=-1$, we find that $\sigma$ is conjugate under
 $\mathrm{PGU}_3(q)$ to $F^f$, which acts by
 $\langle(X,Y,Z)\rangle\mapsto\langle(X^q,Y^q,Z^q)\rangle$.
\end{itemize}

\begin{proposition}\label{prop:unitary-involution-fixed-points}
$\#\{P\in\mathcal U\mid\sigma(P)=P\}=q+1$
for every $\sigma\in\mathrm{P}\Gamma\mathrm{U}_3(q)$ with $|\sigma|=2$.
\end{proposition}
\begin{proof}
It suffices to count the fixed points of the two representatives,
both of which fix $p_\infty$.
\begin{itemize}[leftmargin=*,widest={(II)}]
 \item[\textup{(I)}] Assume that $\sigma=[A]$.
 For $\langle(x,y,1)\rangle\in\mathcal U$, the fixed-point condition
 is $y=-y$, or equivalently $y=0$. Thus the fixed points form the
 block $b_1$ of Lemma~\ref{lem:block-decomposition}, which has $q+1$ points.

 \item[\textup{(II)}] Assume that $\sigma=F^f$.
 For $\langle(x,y,1)\rangle\in\mathcal U$, the fixed-point condition
 is $x,y\in\F_q$. Then $x+x^q=y^{q+1}$ reduces to $2x=y^2$,
 so \eqref{eq:unital-affine-decomposition} gives
 \[
  \{P\in\mathcal U\mid\sigma(P)=P\}
  =\{p_\infty\}\sqcup
    \{\langle(y^2/2,y,1)\rangle\mid y\in\F_q\}.
 \]
 Hence $\sigma$ fixes exactly $q+1$ points.\qedhere
\end{itemize}
\end{proof}

\Needspace{6\baselineskip}
\begin{proposition}\label{prop:non-doubling}
If $q\equiv7\pmod8$, then $U_q^\perp$ is not equivalent to the
generalized doubling of any doubly even binary code.
\end{proposition}
\begin{proof}
By \eqref{eq:psu-even-code-automorphisms} and Fact~\ref{fac:unital-involutions},
\[
\begin{aligned}
 \operatorname{Aut}(U_q^\perp)\cap\operatorname{Alt}(\mathcal U)
 &\overset{\text{\ref{it:unitary-maximal-subgroup}}}{\le}
 N_{\operatorname{Alt}(\mathcal U)}(\mathrm{PSU}_3(q))\\
 &\le N_{\operatorname{Sym}(\mathcal U)}(\mathrm{PSU}_3(q))
 \overset{\text{\ref{it:unitary-normalizer}}}{=}\mathrm{P}\Gamma\mathrm{U}_3(q).
\end{aligned}
\]

Put $m=(q^3+1)/2$ and suppose that there is a coordinate
permutation $\pi\colon\F_2^{2m}\to\F_2^{\mathcal U}$ such that
$\pi(\widetilde{\mathcal D}(C))=U_q^\perp$ for some doubly even
binary code $C$ of length $m$.
Let $\tau$ be the permutation interchanging the two halves, so that
$\tau(x\mid y)=(y\mid x)$.
For $c\in C$ and $r\in R(C)$, we have $c+r\in C$ since $R(C)\subseteq C$.
Thus, by \eqref{eq:generalized-doubling},
\[
 \tau(c\mid c+r)=(c+r\mid (c+r)+r)\in\widetilde{\mathcal D}(C).
\]
Hence $\sigma:=\pi\tau\pi^{-1}$ is a fixed-point-free involution in
$\operatorname{Aut}(U_q^\perp)$. Since $\sigma$ is a product of $m$
disjoint transpositions and $m$ is even, $\sigma\in\operatorname{Alt}(\mathcal U)$.
It follows that $\sigma\in\mathrm{P}\Gamma\mathrm{U}_3(q)$, contrary to
Proposition~\ref{prop:unitary-involution-fixed-points}.
\end{proof}

\begin{proof}[Proof of Theorem~\ref{thm:main}]
\setlength{\emergencystretch}{1.5em}
By Propositions~\ref{prop:unital-dual-graph-code} and~\ref{prop:graph-codes-main},
each of $U_q^\perp$ and $S_P(U_q^\perp)$ is triply even precisely
when $q\equiv7\pmod8$, in which case both are maximal.
The stated parameters follow from Remark~\ref{rem:reduction-M2}.
By Remark~\ref{rem:reduction-non-doubling} and
Proposition~\ref{prop:non-doubling}, neither code is then equivalent
to an extended or generalized doubling.
\end{proof}

\section*{Statements and Declarations}
\begingroup
\setlength{\emergencystretch}{2em}
\noindent Yuto Nogata was supported by JST SPRING, Grant Number \mbox{JPMJSP2152}.
The authors declare that they have no competing interests.
This theoretical study did not generate or analyse any datasets.
All authors worked jointly on this article.\par
\endgroup

\end{document}